\documentclass{amsart}
\usepackage{amsfonts}

\newtheorem{theorem}{Theorem}
\theoremstyle{plain}

\newtheorem{condition}{Condition}

\newtheorem{corollary}{Corollary}

\numberwithin{equation}{section}

\begin{document}
\title[On the problem of Laplace and Legendre]{On the problem of Laplace and
Legendre}
\author{Alexander Kushpel}
\address{Department of Mathematics, \c{C}ankaya University, Ankara, Turkey}
\email{kushpel@cankaya.edu.tr}
\thanks{The author wishes to thank referees and Communicating Editor for
valuable comments which have helped to clarify presentation of the paper.}
\subjclass[2020]{ Primary 41A46, 52A23; Secondary 65D32}
\keywords{Cubature formula, Volume, Convex body}

\begin{abstract}
We consider the problem of Laplace-Legendre on optimal cubature formulas on
two-point homogeneous spaces (i.e. the spheres $\mathbb{S}^{d}$, $%
d=2,3,\cdots $, the real projective spaces $\mathrm{P}^{d}\left( \mathbb{R}%
\right) $, $d=2,3,\cdots $, the complex projective spaces $\mathrm{P}%
^{d}\left( \mathbb{C}\right) $, $d=4,6,\cdots $, the quaternion projective
spaces $\mathrm{P}^{d}\left( \mathbb{H}\right) $, $d=8,12,\cdots $, and the
Cayley elliptic plane $\mathrm{P}^{16}\left( \mathrm{Cay}\right) $). More
pecisely, we offer a new method of evaluation of the rate of convergence of
optimal cubature formulas and widths on a wide range of function sets
generated by multiplier operators on probability spaces. In particular,
sharp orders of the rate of convergence of cubature formulas on standard
Sobolev classes $W_{\infty }^{\gamma }$, $\gamma >0$ on two-point
homogeneous spaces ( are established. It is shown that in the case of the
two-dimensional sphere $\mathbb{S}^{2}$ optimal cubature formulas are
realised on a simple set of "atlas" points which is important in
applications. Also, our method allows to get sharp orders of widths of
Sobolev classes $W_{p}^{\gamma }$ in $L_{q}$, $1\leq q\leq p\leq \infty $, $%
\gamma >0$ on two-point homogeneous spaces.
\end{abstract}

\maketitle

\section{Introduction}

\label{INTRODUCTION}

The problem of numerical integration and reconstruction of smooth functions
is one of the most important in Numerical Analysis and applications. In
Section \ref{GLB} we study the problem of optimal cubature formulas and $n$%
-widths of function classes on general probability spaces $\left( \Omega
,\Sigma ,\nu \right) $. Let us state first the respective extremal problems
which are naturally arise in this area. Let $A$ be a set of real valued
functions, $f:\Omega \rightarrow \mathbb{R}$ and $\left\{ x_{1},\cdots
,x_{n}\right\} $ be a fixed set of points, $z_{k}\in \Omega $, $1\leq k\leq
n $. It is natural to approximate the integral%
\begin{equation}
\int_{\Omega }fd\nu  \label{00}
\end{equation}%
by a cubature formula%
\begin{equation}
\sum_{l=1}^{n}\alpha _{l}f\left( z_{l}\right) ,  \label{11}
\end{equation}%
where $\mathbf{\alpha }=\left( \alpha _{1},\cdots ,\alpha _{n}\right) \in 
\mathbb{R}^{n}$ and to minimise the error%
\begin{equation*}
\kappa _{n}\left( A\right) =\inf_{\left\{ z_{1},\cdots z_{n}\right\} \subset
\Omega }\inf_{\mathbf{\alpha }\in \mathbb{R}^{n}}\sup_{f\in A}\left\vert
\int_{\Omega }fd\nu -\sum_{l=1}^{n}\alpha _{l}f\left( z_{l}\right)
\right\vert .
\end{equation*}%
In more general settings, let $T_{n}\in \mathcal{L}\left( \mathrm{lin}\left(
A\right) ,\mathbb{R}^{n}\right) $,%
\begin{equation*}
\begin{array}{ccc}
T_{n}:\mathrm{lin}A & \longrightarrow & \mathbb{R}^{n} \\ 
f & \longmapsto & \left( f\left( z_{1}\right) ,\cdots ,f\left( z_{n}\right)
\right)%
\end{array}%
\end{equation*}%
be an information operator,%
\begin{equation*}
\varrho \left( f\left( z_{1}\right) ,\cdots ,f\left( z_{n}\right) \right)
=\varrho \circ T_{n}f
\end{equation*}%
be a recovery operator and $\mathcal{R=}$ $\mathbb{R}^{\mathbb{R}^{n}}$ be
the set of all functions $\varrho :\mathbb{R}^{n}\rightarrow \mathbb{R}$.
Consider the extremal problem%
\begin{equation*}
\kappa _{n}^{^{\prime }}\left( A\right) =\inf_{\left\{ z_{1},\cdots
,z_{n}\right\} \subset \Omega }\inf_{\varrho \in \mathcal{R}}\sup_{f\in
A}\left\vert \int_{\Omega }fd\nu -\sum_{k=1}^{n}\varrho \circ
T_{n}f\right\vert .
\end{equation*}%
Clearly,%
\begin{equation}
\kappa _{n}^{^{\prime }}\left( A\right) \leq \kappa _{n}\left( A\right) ,
\label{22}
\end{equation}%
\begin{equation}
A\subset B\Rightarrow \kappa _{n}\left( A\right) \leq \kappa _{n}\left(
B\right)  \label{222}
\end{equation}%
and%
\begin{equation}
\kappa _{n}\left( \delta A\right) =\left\vert \delta \right\vert \kappa
_{n}\left( A\right) \text{, }\forall \delta \in \mathbb{R}\text{.}
\label{2222}
\end{equation}%
We give general lower bounds for $\kappa _{n}^{^{\prime }}\left( A\right) $
in Section \ref{GLB}. Observe that the theory of cubature formulas has a
very long history and the first references are coming from the ancient
times. Different important methods of computing of integrals have been
developed by Lagrange, Newton, Cotes, Chebyshev, Bernstein, Krylov,
Nikol'skij, Sobolev and many others. During the past decades the problem of
optimal cubature formulas has attracted a lot of attention. For example, the
entire Oberwolfach Special Issue of the Journal of Complexity (v19 (3) 2003)
was dedicated to this range of problems.

In Section \ref{GLB} we show connections of the problem of optimal cubature
formulas with Gelfand widths which are defined as 
\begin{equation*}
d^{n}\left( A,X\right) =\inf_{L^{n}}\sup_{x\in L^{n}\cap A}\left\Vert
x\right\Vert \text{, \textrm{codim}}L^{n}=n,
\end{equation*}%
where $X$ is a Banach space with the norm $\left\Vert \cdot \right\Vert $, $%
A\subset X$ is an origin-symmetric set ($-A=A$) and Kolmogorov widths 
\begin{equation*}
d_{n}\left( A,X\right) =\inf_{L_{n}\subset X}\sup_{x\in A}\inf_{y\in
L_{n}}\left\Vert x-y\right\Vert \text{, }\dim L_{n}=n.
\end{equation*}%
In Section \ref{EXAMPLES} we present some important applications of results
obtained in Section \ref{GLB}. In particular, the problem of numerical
integration on $\mathbb{S}^{d}$, the unit sphere in $\mathbb{R}^{d+1}$, $%
d\geq 2$ is one of the most important is this range of problems. Observe
that the Theory of Functions on $\mathbb{S}^{2}$ has been initiated in the
eighteens century in classical works of Laplace and Legendre when the first
cubature formulas appeared. Therefore, the problem of optimal cubature
formulas on $\mathbb{S}^{2}$, or $\mathbb{S}^{d}$, in general, remains open
since that time and it is natural to call one as the problem of Laplace and
Legendre \cite{KU-FUNC}. In the one-dimensional case, on $\mathbb{S}^{1}$,
the unit circle, it is well known that the formula of rectangles on an
equidistant partition $x_{k}=\frac{2\pi k}{n}$, $1\leq k\leq n$ on $\mathbb{S%
}^{1}$,%
\begin{equation}
\int_{\mathbb{S}^{1}}f\left( x\right) dx\approx \frac{1}{n}%
\sum_{k=1}^{n}f\left( \frac{2\pi k}{n}\right)  \label{3}
\end{equation}%
is optimal on Sobolev classes $W_{\infty }^{r}\left( \mathbb{S}^{1}\right)
=\left\{ f\left\vert \left\Vert f^{\left( r\right) }\right\Vert _{\infty
}\leq 1\right. \right\} $, $r\in \mathbb{N}$. Observe that analogous result
is unknown for fractional values of $r>0$. A fundamental problem in this
area is to find optimal distribution of data points $\left\{ x_{1},\cdots
,x_{n}\right\} \subset \mathbb{S}^{d}$ and coefficients $\left\{ \alpha
_{1},\cdots ,\alpha _{n}\right\} $ in (\ref{11}) to approximate the integral
(\ref{00}). Even in the case of $\mathbb{S}^{2}$ it is not possible to
construct, in general, equidistributed partition since there are finitely
many polyhedral groups. Since equidistant partition of $\mathbb{S}^{1}$
gives optimal quadrature formulas (\ref{3}) for $W_{\infty }^{r}\left( 
\mathbb{S}^{1}\right) $ then many researchers tried to apply a similar
approach in the case of $\mathbb{S}^{d}$, $d\geq 2$. Different attempts to
find sets of points on the sphere which can imitate the role of roots of
unity on the unit circle usually led to a range of deep problems from the
Geometry of Numbers, Theory of Potential, e.t.c., and usually these
approaches give just a measure of a uniform distribution of data points (for
example, cup discrepancy \cite{GRABNER} or minimum energy configurations 
\cite{DEPC}, \cite{SAFF}). It was remarked in \cite{SLOAN} that "the problem
of finding a set of interpolation points that yields a good uniform
approximation, or of understanding how good such approximants can be,
remains elusive". Observe that such approximants were constructed in \cite%
{KU-0}. The problem of finding almost uniformly distributed sets of points
on $\mathbb{S}^{2}$ is a difficult computational problem. Extensive
computations for optimal configurations have been reported in a number of
articles (see e.g. \cite{GLASSER}, \cite{SAFF}). The next and probably much
more challanging step in this direction is to find the respective rates of
convergens of cubature formulas (\ref{11}) on standard Sobolev classes $%
W_{\infty }^{r}\left( \mathbb{S}^{2}\right) $ to understand their usefulness
in applications. Let $\Omega =\mathbb{M}^{d}$ be a two-point homogeneous
space. A complete classification of the two-point homogeneous spaces $%
\mathbb{M}^{d}$, $\dim \mathbb{M}^{d}=d>1$, was given in \cite{35}. They are
the real spheres $\mathbb{S}^{d}$, $d=2,3,\cdots ,$ the real projective
spaces $\mathbb{P}^{d}\left( \mathbb{R}\right) $, $d=2,3,\cdots $, the
complex projective spaces $\mathbb{P}^{d}\left( \mathbb{C}\right) $, $%
d=4,6,\cdots ,$ the quaternion projective spaces $\mathbb{P}^{d}\left( 
\mathbb{H}\right) $, $d=8,12,\cdots ,$ and the Cayley elliptic plane $%
\mathbb{P}^{16}\left( \mathrm{Cay}\right) $. For more information on this
classification, see \cite{5}, \cite{7}, \cite{11} and \cite{12}.

In the case of the standard Sobolev classes $W_{\infty }^{r}$, $r>0$ on $%
\mathbb{M}^{d}$ defined in Section \ref{EXAMPLES} we have \cite{KU-FUNC} 
\begin{equation*}
\kappa _{n}\left( W_{\infty }^{r}\right) =\kappa _{n}^{^{\prime }}\left(
W_{\infty }^{r}\right) \gg C\left( \epsilon \right) n^{-\frac{r}{d}}\left(
\log n\right) ^{-\left( 1+\epsilon \right) },
\end{equation*}%
where $C\left( \epsilon \right) >0$ depends just on $\epsilon >0$. This
estimate remains valid in the case of compact homogeneous Riemannian
manifolds \cite{KU-FUNC}, \cite{KUT}, \cite{KU-2}. In Section \ref{EXAMPLES}
we show that in the case of two-point homogeneous spaces $\mathbb{M}^{d}$,%
\begin{equation}
\kappa _{n}\left( W_{\infty }^{\gamma }\left( \mathbb{M}^{d}\right) \right)
=\kappa _{n}^{^{\prime }}\left( W_{\infty }^{\gamma }\left( \mathbb{M}%
^{d}\right) \right) \asymp n^{-\frac{\gamma }{d}}\text{, }\gamma >0.
\label{SOB1}
\end{equation}%
Remark that (\ref{SOB1}) generalises upper bound in the case of $\mathbb{S}%
^{2}$ \cite{KU-0}, 
\begin{equation*}
\kappa _{n}\left( W_{\infty }^{\gamma }\left( \mathbb{S}^{2}\right) \right)
=\kappa _{n}^{^{\prime }}\left( W_{\infty }^{\gamma }\left( \mathbb{S}%
^{2}\right) \right) \ll n^{-\frac{\gamma }{2}}\text{, }\gamma >0.
\end{equation*}%
Moreover, a simple system of "atlas" points gives the optimal order of
convergence \cite{KU-0}. More precisely, let $d\nu $ be the Haar measure on $%
\mathbb{S}^{2}$. We parametrise the points on $\mathbb{S}^{2}$ by their
spherical coordinates $x=\left( \theta ,\phi \right) \in \left[ 0,\pi \right]
\times \left[ 0,2\pi \right) $. Let $b=2m$, $m\in \mathbb{N}$, $\theta _{l}=%
\frac{\pi l}{2b}$, $0\leq l\leq 2b-1$, $\phi _{k}=\frac{\pi k}{b}$, $0\leq
k\leq 2b-1$ and 
\begin{equation*}
a_{l}^{b}=\frac{1}{2b^{2}}\sin \left( \frac{l\pi }{2b}\right) \sum_{s=0}^{%
\frac{b}{2}-1}\sin \left( \frac{\left( 2s+1\right) l\pi }{2b}\right)
\end{equation*}%
then \cite{KU-0} 
\begin{equation*}
\sup_{f\in W_{\infty }^{\gamma }\left( \mathbb{S}^{2}\right) }\left\vert
\int_{\mathbb{S}^{2}}fd\nu -\sum_{\theta _{l},\phi _{k}}a_{l}^{b}f\left(
\theta _{l},\phi _{k}\right) \right\vert \ll n^{-\frac{\gamma }{2}}\text{, }%
b\rightarrow \infty ,
\end{equation*}%
or 
\begin{equation*}
\kappa _{n}^{^{\prime }}\left( W_{\infty }^{\gamma }\left( \mathbb{S}%
^{2}\right) \right) =\kappa _{n}\left( W_{\infty }^{\gamma }\left( \mathbb{S}%
^{2}\right) \right) \ll n^{-\frac{^{\gamma }}{2}}
\end{equation*}%
for any $\gamma >0$.

Also, in Section \ref{EXAMPLES} we present new results on $n$-widths of
multiplier operators on two-point homogeneous spaces. In particular, we show
that%
\begin{equation}
d_{n}\left( W_{\infty }^{\gamma },L_{1}\right) \asymp n^{-\frac{^{\gamma }}{2%
}}\text{, }\gamma >0.  \label{WIDTH11}
\end{equation}
Observe that (\ref{WIDTH11}) improves estimates 
\begin{equation*}
n^{-\frac{^{\gamma }}{2}}\left( \log n\right) ^{-\frac{1}{2}}\ll d_{n}\left(
W_{\infty }^{\gamma },L_{1}\right) \ll n^{-\frac{^{\gamma }}{2}}
\end{equation*}%
which follows from \cite{KU-3}. Note that incorrect proofs of\ the orders of 
$d_{n}\left( W_{\infty }^{\gamma },L_{1}\right) $ in the case of two-point
homogeneous spaces were presented in \cite{FENG} (see, e.g. \cite{KUT} for
more information).

We use several universal constants which enter into the estimates. These
positive constants are denoted by $C_{1}$, $C_{2}$ etc. We did not carefully
distinguish between the different constants, neither did we try to get good
estimates for them. Different constants are denoted by the same symbol $C$, $%
C_{1}$,$C_{2}$ etc in different parts of this article. For easy of notation
we will write $a_{n}\ll b_{n}$ for two sequences if $a_{n}\leq Cb_{n}$ for
all $n\in \mathbb{N}$ and $a_{n}\asymp b_{n}$ if $C_{1}b_{n}\leq a_{n}\leq
C_{2}b_{n}$ for all $n\in \mathbb{N}$ and some constants $C_{1}$,$C_{2}$.
Throughout the text $[a]$ denotes the integer part of $a\in \mathbb{R}$.

\bigskip

\section{General bounds for $\protect\kappa _{n}\left( A\right) $ and $%
\protect\kappa _{n}^{^{\prime }}\left( A\right) $}

\label{GLB}

Let us specify function classes $A$. Let $L_{p}=L_{p}\left( \Omega ,\Sigma
,\nu \right) $ be the set of all $\nu $-measurable $\left( \int_{\Omega
}d\nu =1\right) $ functions $\varphi :\Omega \rightarrow \mathbb{R}$ of
finite norm $\left\Vert \varphi \right\Vert _{p}$ given by 
\begin{equation*}
\left\Vert \varphi \right\Vert _{p}=\left\{ 
\begin{array}{cc}
\left( \int_{\Omega }\left\vert \varphi \right\vert ^{p}d\nu \right) ^{\frac{%
1}{p}}, & 1\leq p<\infty , \\ 
\mathrm{ess}\sup \left\vert \varphi \right\vert , & p=\infty%
\end{array}%
\right.
\end{equation*}%
and $U_{p}=\left\{ \varphi \left\vert \left\Vert \varphi \right\Vert
_{p}\leq 1\right. \right\} $ be the unit ball in $L_{p}$. The inner product
of functions $f$ and $g$ in $L_{2}$ we define as usual%
\begin{equation*}
\left[ f,g\right] =\int_{\Omega }fgd\nu .
\end{equation*}%
Let $\phi _{k}:\Omega \rightarrow \mathbb{R}$, $\phi _{k}\in L_{\infty }$, $%
k\in \mathbb{N}$, $\phi _{1}\equiv 1$, be a fixed orthonormal system on $%
\left( \Omega ,\Sigma ,\nu \right) $. For any $\varphi \in L_{p}$, $1\leq
p\leq \infty $ we define the sequence of Fourier coefficients $c_{k}\left(
\varphi \right) =\left[ \varphi ,\phi _{k}\right] $, $k\in \mathbb{N}$ and
associate the formal Fourier series%
\begin{equation*}
\varphi \sim \sum_{k=1}^{\infty }c_{k}\left( \varphi \right) \phi _{k}\text{.%
}
\end{equation*}%
The Fourier sum of order $m$ is defined as%
\begin{equation*}
S_{m}\left( \varphi \right) =\sum_{k=1}^{m}c_{k}\left( \varphi \right) \phi
_{k}\text{.}
\end{equation*}%
Let $\Lambda =\left\{ \lambda _{k}\text{, }k\in \mathbb{N}\right\} $ be a
sequence of real numbers. We say that multiplier operator $\Lambda $ is of $%
\left( p,q\right) $-type if for any $\varphi \in L_{p}$ there is a function $%
f=\Lambda \varphi \in L_{q}$, where%
\begin{equation*}
f\sim \sum_{k=1}^{\infty }\lambda _{k}c_{k}\left( \varphi \right) \phi _{k}
\end{equation*}%
and $f\in \Lambda U_{q}$ if $\varphi \in U_{q}=\left\{ \varphi \left\vert
\left\Vert \varphi \right\Vert _{q}\leq 1\right. \right\} $. Let $\mathcal{T}%
_{n}=\mathrm{lin}\left\{ \phi _{k}\text{, }1\leq k\leq n\right\} $, $\phi
_{1}\equiv 1$, and 
\begin{equation*}
E\left( A\text{, }\mathcal{T}_{n}\text{, }L_{\infty }\right) =\sup_{f\in
A}\inf_{t_{n}\in \mathcal{T}_{n}}\left\Vert f-t_{n}\right\Vert _{\infty }
\end{equation*}%
be the best approximation of $A\subset L_{\infty }$ in $L_{\infty }$.

We will need to assume several technical conditions on $\mathcal{T}_{n}=%
\mathrm{lin}\left\{ \phi _{k}\text{, }1\leq k\leq n\right\} $ , $\phi
_{1}\equiv 1$.

\begin{condition}
\label{DEF-EB} \cite{KU-1} We say that orthonormal system $\left\{ \phi _{k}%
\text{, }k\in \mathbb{N}\right\} $ on probability space $\left( \Omega
,\Sigma ,\nu \right) $ is essentially bounded if \ for any $0<C<1$ and $n\in 
\mathbb{N}$ there exists a set of orthonormal functions $\left\{ \xi _{k}%
\text{, }1\leq k\leq m\right\} \subset \mathcal{T}_{n}$, $m=\left[ Cn\right] 
$ such that%
\begin{equation*}
\max \left\{ \left\Vert \xi _{k}\right\Vert _{\infty }\left\vert 1\leq k\leq
m\right. \right\} \leq M\text{,}
\end{equation*}%
where $M$ depends just on $C$.
\end{condition}

\begin{condition}
\label{C1} There exist $x_{s}\in \Omega $ and $\alpha _{s}\geq 0$, $1\leq
s\leq m$ such that cubature formula $\sum_{s=1}^{m}\alpha _{s}f\left(
x_{s}\right) $ is exact on polynomials $t_{n}\in \mathcal{T}_{n}=\mathrm{lin}%
\left\{ \phi _{k}\text{, }1\leq k\leq n\right\} $ , $\phi _{1}\equiv 1$ i.e. 
\begin{equation*}
\int_{\Omega }t_{n}d\nu =\sum_{s=1}^{m}\alpha _{s}t_{n}\left( x_{s}\right)
\end{equation*}%
for any $t_{n}\in \mathcal{T}_{n}$.
\end{condition}

\begin{condition}
\label{C2} There exist $x_{s}\in \Omega $, $1\leq s\leq m$ such that for any 
$t_{n}\in \mathcal{T}_{n}$ we have 
\begin{equation*}
\left\Vert t_{n}\right\Vert _{\infty }\leq C\max_{1\leq s\leq m}\left\vert
t_{n}\left( x_{s}\right) \right\vert ,
\end{equation*}%
where $m\leq C_{1}n$, $C_{1}>1$.
\end{condition}

\begin{condition}
\label{C3} For any $t_{n}^{\left( 1\right) }\in \mathcal{T}_{n}$ and $%
t_{n}^{\left( 2\right) }\in \mathcal{T}_{n}$ we have $t_{n}^{\left( 1\right)
}\cdot t_{n}^{\left( 2\right) }\in \mathcal{T}_{2n}$.
\end{condition}

\bigskip

\begin{condition}
\label{C4} There is $C>0$ such that $\sum_{k=1}^{n}\phi _{k}^{2}\leq Cn$ for
any $n\in \mathbb{N}$.
\end{condition}

\begin{theorem}
\label{MAIN-U} \bigskip \bigskip Let $A\subset C\left( \Omega \right) $ be a
set of functions on $\Omega $ with normalised measure $\nu $. Assume $%
\mathcal{T}_{m}$ satisfy Condition \ref{C1} then 
\begin{equation*}
\kappa _{m}\left( A\right) \leq 2E\left( A\text{, }\mathcal{T}_{m}\text{, }%
L_{\infty }\right) .
\end{equation*}
\end{theorem}

\begin{proof}
Observe that 
\begin{equation*}
1=\int_{\Omega }d\nu =\sum_{k=1}^{m}\alpha _{k}.
\end{equation*}%
Hence, for any $t_{n}\in \mathcal{T}_{n}$ we have 
\begin{equation*}
\kappa _{m}\left( A\right) \leq \sup_{f\in A}\left\vert \int_{\Omega }fd\nu
-\sum_{k=1}^{m}\alpha _{k}f\left( x_{k}\right) \right\vert
\end{equation*}%
\begin{equation*}
=\sup_{f\in A}\left\vert \int_{\Omega }\left( f-t_{m}\right) d\nu -\left(
\sum_{k=1}^{m}\alpha _{k}f\left( x_{k}\right) -\int_{\Omega }t_{m}d\nu
\right) \right\vert
\end{equation*}%
\begin{equation*}
=\sup_{f\in A}\left\vert \int_{\Omega }\left( f-t_{m}\right) d\nu -\left(
\sum_{k=1}^{m}\alpha _{k}\left( f\left( x_{k}\right) -t_{m}\left(
x_{k}\right) \right) \right) \right\vert
\end{equation*}%
\begin{equation*}
\leq E\left( A\text{, }\mathcal{T}_{m}\text{, }L_{\infty }\right) +E\left( A%
\text{, }\mathcal{T}_{m}\text{, }L_{\infty }\right) \sum_{k=1}^{m}\alpha _{k}
\end{equation*}%
\begin{equation*}
\leq 2E\left( A\text{, }\mathcal{T}_{m}\text{, }L_{\infty }\right) .
\end{equation*}
\end{proof}

We turn to the lower bounds now. Let $\mathbf{e}_{1},\cdots ,\mathbf{e}_{n}$
be the canonical basis in $\mathbb{R}^{n}$, $\alpha =\left( \alpha
_{1},\cdots ,\alpha _{n}\right) \in \mathbb{R}^{n}$, $\beta =\left( \beta
_{1},\cdots ,\beta _{n}\right) \in \mathbb{R}^{n}$ and $\left\langle \alpha
,\beta \right\rangle =\sum_{k=1}^{n}\alpha _{k}\beta _{k}$. Let $\left\Vert
\alpha \right\Vert _{\left( 2\right) }=\left\langle \alpha ,\alpha
\right\rangle ^{\frac{1}{2}}$ be the Euclidean norm on $\mathbb{R}^{n}$, $%
l_{n}^{2}=\left( \mathbb{R}^{n}\text{, }\left\Vert \alpha \right\Vert
_{\left( 2\right) }\right) $. Denote by $B_{\left( 2\right) }^{n}=\left\{
\alpha \left\vert \alpha \in \mathbb{R}^{n}\text{, }\left\Vert \alpha
\right\Vert _{\left( 2\right) }\leq 1\right. \right\} $ the canonical unit
ball in $\mathbb{R}^{n}$ and by $\mathrm{Vol}_{n}$ the standard $n$%
-dimensional volume of subsets in $\mathbb{R}^{n}$. Let $\mathbb{S}%
^{n-1}=\left\{ \alpha \left\vert \alpha \in \mathbb{R}^{n}\text{, }%
\left\Vert \alpha \right\Vert _{\left( 2\right) }=1\right. \right\} $ be the
unit sphere in $\mathbb{R}^{n}$. Let $V\subset \mathbb{R}^{n}$ and $W\subset 
\mathbb{R}^{n}$ be origin-symmetric sets. Denote by 
\begin{equation*}
\mathrm{rad}(V|W):=\sup \{\left\Vert \alpha \right\Vert _{W}|\alpha \in V\}
\end{equation*}%
the radius of $V$ in $(\mathbb{R}^{n}$, $\left\Vert \cdot \right\Vert _{W})$%
. Let $V\subset \mathbb{R}^{n}$ and $\mathrm{P}\left( L_{s}\right) :\mathbb{R%
}^{n}\rightarrow L_{s}$ be the operator of orthogonal projection onto $s$%
-dimensional subspace $L_{s}\subset \mathbb{R}^{n}$. Let $\mathbf{O}\left(
n\right) $ be the orthogonal group in $\mathbb{R}^{n}$, then the
Grassmannian $\mathbb{G}\left( s,n\right) =\mathbf{O}\left( n\right) /%
\mathbf{O}\left( s\right) \times \mathbf{O}\left( n-s\right) $ is the space
of $s$-dimensional subspaces $L_{s}\in \mathbb{G}\left( s,n\right) $ in $%
\mathbb{R}^{n}$. Define%
\begin{equation*}
\begin{array}{ccc}
\Upsilon \left( L_{s},V\right) & \longrightarrow & \mathbb{R} \\ 
L_{s} & \longmapsto & \mathrm{Vol}_{s}\left( V\cap L_{s}\right) .%
\end{array}%
\end{equation*}%
Let $\mathcal{T}_{n}=\mathrm{lin}\{\phi _{1},\cdots ,\phi _{n}\}\subset
L_{p} $ be a fixed orthonormal system on $\left( \Omega ,\Sigma ,\nu \right) 
$ and \textrm{J} be the coordinate isomorphism,%
\begin{equation*}
\begin{array}{ccc}
\mathrm{J:}\mathbb{R}^{n} & \longrightarrow & \mathcal{T}_{n} \\ 
a & \longmapsto & t_{n}^{a}=\sum_{k=1}^{n}a_{k}\phi _{k}.%
\end{array}%
\end{equation*}%
The definition $\left\Vert a\right\Vert _{\left( \mathrm{J,}p\right)
}:=\left\Vert t_{n}^{a}\right\Vert _{p}$ induces a norm on $\mathbb{R}^{n}$.
Observe that for any $1\leq p\leq \infty $ the set 
\begin{equation*}
B_{\left( \mathrm{J},p\right) }^{n}:=\left\{ a\left\vert a\mathbf{\in }%
\mathbb{R}^{n}\text{, }\left\Vert a\right\Vert _{\left( \mathrm{J,}p\right)
}\leq 1\right. \right\}
\end{equation*}%
is origin-symmetric and convex body in $\mathbb{R}^{n}$.

\begin{theorem}
\label{BAKHVALOV} \cite{BAKHVALOV} Let $A$ be a convex origin-symmetric
subset of a Banach space $X$,%
\begin{equation*}
\begin{array}{ccc}
T_{n}:X & \longrightarrow & \mathbb{R}^{n} \\ 
T_{n}x & \longmapsto & \left( \left\langle x_{1}^{^{\prime }},x\right\rangle
,\cdots ,\left\langle x_{n}^{^{\prime }},x\right\rangle \right) ,%
\end{array}%
\end{equation*}%
$x_{k}^{^{\prime }}\in X^{^{\prime }}$, $1\leq k\leq n$ and $\xi \left(
x\right) =\left\langle x_{0}^{^{\prime }},x\right\rangle $ be a linear
functional, $x_{0}^{^{\prime }}\in X^{^{\prime }}$. Then 
\begin{equation*}
\inf_{\varrho \in \mathcal{R}}\sup_{x\in A}\left\vert \xi \left( x\right)
-\varrho \circ T_{n}\right\vert =\inf_{\left( a_{1},\cdots ,a_{n}\right) \in 
\mathbb{R}^{n}}\sup_{x\in A}\left\vert \xi \left( x\right)
-\sum_{k=1}^{n}a_{k}\left\langle x_{k}^{^{\prime }},x\right\rangle
\right\vert
\end{equation*}%
where $\mathcal{R=}\mathbb{R}^{\mathbb{R}^{n}}$ is the set of all functions $%
\varrho :\mathbb{R}^{n}\rightarrow \mathbb{R}$. That is for the recovery of
\ linear functionals using linear information it is sufficient to use linear
methods.
\end{theorem}

The next statement gives general lower bounds for $\kappa _{n}^{^{\prime
}}\left( \Lambda U_{\infty }\right) $.

\begin{theorem}
\bigskip \label{LOWER-G} Let for some $\rho _{m}>0$, $m=\left[ Cn\right] $
and $C>1$ we have $\rho _{m}U_{\infty }\cap \mathcal{T}_{m}\subset \Lambda
U_{\infty }$. Assume that $\mathcal{T}_{m}$ satisfies Conditions \ref{C2}, %
\ref{C3},\ \ref{C4}. Then for some $C_{1}>0$ and any $n\in \mathbb{N}$ we
have 
\begin{equation*}
\kappa _{n}^{^{\prime }}\left( \Lambda U_{\infty }\right) \geq C_{1}\rho
_{m}.
\end{equation*}
\end{theorem}

\begin{proof}
Observe that $\Lambda U_{\infty }$ is convex origin-symmetric subset of $%
L_{\infty }$. Applying Theorem \ref{BAKHVALOV} we get%
\begin{equation*}
\kappa _{n}^{^{\prime }}\left( \Lambda U_{\infty }\right) =\kappa _{n}\left(
\Lambda U_{\infty }\right)
\end{equation*}%
\begin{equation*}
=\inf_{\left\{ z_{1},\cdots ,z_{n}\right\} \subset \Omega }\inf_{\left\{
\alpha _{1},\cdots ,\alpha _{n}\right\} }\sup_{f\in \Lambda U_{\infty
}}\left\vert \int_{\Omega }fd\nu -\sum_{l=1}^{n}\alpha _{l}f\left(
z_{l}\right) \right\vert
\end{equation*}%
\begin{equation*}
\geq \inf_{T_{n}}\sup_{f\in \Lambda U_{\infty }\cap \ker T_{n}}\left\vert
\int_{\Omega }fd\nu \right\vert
\end{equation*}%
\begin{equation}
\geq \inf_{L^{n}}\sup_{f\in \Lambda U_{\infty }\cap L^{n}}\left\vert
\int_{\Omega }fd\nu \right\vert ,  \label{GELF-KAPPA}
\end{equation}%
where $T_{n}f=\left( f\left( z_{1}\right) ,\cdots ,f\left( z_{l}\right)
\right) $, $z_{l}\in \Omega $, $1\leq l\leq n$ and $L^{n}$ is any subspace
of codimension $n$. Let $L_{s}\subset \mathbb{R}^{n}$, $1\leq s\leq n-1$ be
any $s$-dimensional subspace, $L_{s}^{\perp }$ be the orthogonal complement
of $L_{s}$ in $\mathbb{R}^{n}$ and $B_{\left( \mathrm{J},\infty \right)
}^{n}=\mathrm{J}^{-1}\left( U_{\infty }\cap \mathcal{T}_{n}\right) \subset 
\mathbb{R}^{n}$. Then%
\begin{equation*}
\mathrm{Vol}_{n}\left( B_{\left( \mathrm{J},\infty \right) }^{n}\right)
=\int_{B_{\left( \mathrm{J},\infty \right) }^{n}}dz
\end{equation*}%
\begin{equation}
=\int_{\mathrm{P}\left( L_{s}^{\perp }\right) B_{\left( \mathrm{J},\infty
\right) }^{n}}\mathrm{Vol}_{s}\left( B_{\left( \mathrm{J},\infty \right)
}^{n}\cap \left( z+L_{s}\right) \right) dz.  \label{V1}
\end{equation}%
Involving standard arguments connected with the Brunn-Minkowski theorem (see
e.g. \cite{BM}, \cite{KU-FUNC}, \cite{KUT}) we get%
\begin{equation}
\mathrm{Vol}_{s}\left( B_{\left( \mathrm{J},\infty \right) }^{n}\cap \left(
z+L_{s}\right) \right) \leq \mathrm{Vol}_{s}\left( B_{\left( \mathrm{J}%
,\infty \right) }^{n}\cap L_{s}\right) \text{, }\forall z\in \mathrm{P}%
\left( L_{s}^{\perp }\right) B_{\left( \mathrm{J},\infty \right) }^{n}
\label{V2}
\end{equation}%
Observe that $B_{\left( \mathrm{J},\infty \right) }^{n}\subset B_{\left(
2\right) }^{n}$. Hence, $\mathrm{P}\left( L_{s}^{\perp }\right) B_{\left( 
\mathrm{J},\infty \right) }^{n}\subset \mathrm{P}\left( L_{s}^{\perp
}\right) B_{\left( 2\right) }^{n}$. Hence, comparing (\ref{V1}) and (\ref{V2}%
) we get%
\begin{equation*}
\mathrm{Vol}_{n}\left( B_{\left( \mathrm{J},\infty \right) }^{n}\right) \leq 
\mathrm{Vol}_{s}\left( B_{\left( \mathrm{J},\infty \right) }^{n}\cap
L_{s}\right) \mathrm{Vol}_{n-s}\left( \mathrm{P}\left( L_{s}^{\perp }\right)
B_{\left( \mathrm{J},\infty \right) }^{n}\right)
\end{equation*}%
\begin{equation}
\leq \mathrm{Vol}_{s}\left( B_{\left( \mathrm{J},\infty \right) }^{n}\cap
L_{s}\right) \mathrm{Vol}_{n-s}\left( B_{\left( 2\right) }^{n-s}\right)
\label{V3}
\end{equation}%
Applying (\ref{V3}) we find 
\begin{equation*}
\mathrm{rad}(B_{\left( \mathrm{J},\infty \right) }^{n}\cap L_{s}|B_{\left(
2\right) }^{s})\geq \left( \frac{\mathrm{Vol}_{s}\left( B_{\left( \mathrm{J}%
,\infty \right) }^{n}\cap L_{s}\right) }{\mathrm{Vol}_{s}\left( B_{\left(
2\right) }^{s}\right) }\right) ^{\frac{1}{s}}
\end{equation*}%
\begin{equation}
\geq \left( \frac{\mathrm{Vol}_{s}\left( B_{\left( \mathrm{J},\infty \right)
}^{n}\right) }{\mathrm{Vol}_{s}\left( B_{\left( 2\right) }^{s}\right) 
\mathrm{Vol}_{n-s}\left( B_{\left( 2\right) }^{n-s}\right) }\right) ^{\frac{1%
}{s}}.  \label{VOL2}
\end{equation}%
for any $L_{s}\in \mathbb{G}\left( s,n\right) $. It is known \cite{TEML},
p.540 that%
\begin{equation}
\mathrm{Vol}_{n}\left( B_{\left( \mathrm{J},\infty \right) }^{n}\right) \geq
C^{n}n^{\frac{n}{2}}  \label{TEML-2026}
\end{equation}%
if $\mathcal{T}_{n}$ satisfies Conditions \ref{C2} and \ref{C4}. Applying
Stirling formula we obtain 
\begin{equation*}
\left( \mathrm{Vol}_{n}\left( B_{\left( 2\right) }^{n}\right) \right) ^{%
\frac{1}{n}}=\left( \frac{\pi ^{\frac{n}{2}}}{\Gamma \left( \frac{n}{2}%
+1\right) }\right) ^{\frac{1}{n}}\asymp n^{-\frac{1}{2}}.
\end{equation*}%
Therefore, by (\ref{TEML-2026})%
\begin{equation}
\left( \mathrm{Vol}_{n}\left( B_{\left( \mathrm{J},\infty \right)
}^{n}\right) \right) ^{\frac{1}{n}}\geq C\left( \mathrm{Vol}_{n}\left(
B_{\left( 2\right) }^{n}\right) \right) ^{\frac{1}{n}}.  \label{TEML111}
\end{equation}
Comparing (\ref{TEML111}) and (\ref{VOL2}) we get%
\begin{equation*}
\mathrm{rad}(B_{\left( \mathrm{J},\infty \right) }^{n}\cap L_{s}|B_{\left(
2\right) }^{s})\geq \left( \frac{\mathrm{Vol}_{n}\left( B_{\left( 2\right)
}^{n}\right) }{\mathrm{Vol}_{s}\left( B_{\left( 2\right) }^{s}\right) 
\mathrm{Vol}_{n-s}\left( B_{\left( 2\right) }^{n-s}\right) }\right) ^{\frac{1%
}{s}}.
\end{equation*}

It is known that (see e.g. \cite{KUT})

\begin{equation}
\left( \frac{\mathrm{Vol}_{n}\left( B_{\left( 2\right) }^{n}\right) }{%
\mathrm{Vol}_{s}\left( B_{\left( 2\right) }^{s}\right) \mathrm{Vol}%
_{n-s}\left( B_{\left( 2\right) }^{n-s}\right) }\right) ^{\frac{1}{s}}\geq C,
\label{R11}
\end{equation}%
where $C_{1}n\leq s\leq C_{2}n$, $0<C_{1}<C_{2}<1$. Consequently, $\Upsilon
\left( L_{s},B_{\left( \mathrm{J},\infty \right) }^{n}\right) \geq C^{s}$.
This implies that 
\begin{equation}
\mathrm{rad}(B_{\left( \mathrm{J},\infty \right) }^{n}\cap L_{s}|B_{\left(
2\right) }^{s})\geq C.  \label{R2}
\end{equation}%
for any $0<\lambda <1$ and $s=\left[ \lambda n\right] $.

Comparing (\ref{GELF-KAPPA}) and (\ref{R2}) we find that for any fixed $%
\left\{ x_{1},\cdots ,x_{s}\right\} \subset \Omega $, there is a polynomial $%
t_{n}^{\ast }\in \mathcal{T}_{n}$ such that 
\begin{equation*}
t_{n}^{\ast }\left( x_{k}\right) =0\text{, }1\leq k\leq s\text{, }\left\Vert
t_{n}^{\ast }\right\Vert _{\infty }=1
\end{equation*}%
and%
\begin{equation*}
\left\Vert t_{n}^{\ast }\right\Vert _{2}\geq C_{\lambda },
\end{equation*}%
where $C_{\lambda }>0$ depends just on $\lambda $. Consider the polynomial $%
\gamma _{2n}=\left( t_{n}^{\ast }\right) ^{2}$. By the Property \ref{C3} $%
\gamma _{2n}\in \mathcal{T}_{2n}$. Clearly, 
\begin{equation*}
\gamma _{2n}\geq 0,\left\Vert \gamma _{2n}\right\Vert _{\infty }=1\text{, }%
\gamma _{2n}\left( x_{k}\right) =0,1\leq k\leq s
\end{equation*}%
and 
\begin{equation*}
\int_{\Omega }\gamma _{2n}d\nu \geq C_{\lambda }^{2}.
\end{equation*}%
Comparing (\ref{22}), (\ref{222}), (\ref{2222}) and (\ref{GELF-KAPPA}) we
get the proof.
\end{proof}

The next statement gives lower bounds for%
\begin{equation*}
\min \left\{ \mathrm{rad}\left( \mathbf{A}B_{\left( j,p\right) }^{n}\cap
L_{s}\left\vert B_{\left( j,q\right) }^{n}\cap L_{s}\right. \right)
\left\vert L_{s}\in \mathbb{G}\left( s,n\right) \right. \right\} .
\end{equation*}

\begin{theorem}
\label{RAD-MAIN} Let $\mathbf{A}$ be $n\times n$ matrix, $\det \mathbf{A\neq
0}$, 
\begin{equation*}
\varrho _{n}=\left( \rho \left( \left( \mathbf{A}^{-1}\right) ^{\ast }%
\mathbf{A}^{-1}\right) \right) ^{-\frac{1}{2}}
\end{equation*}%
and 
\begin{equation*}
\rho \left( \left( \mathbf{A}^{-1}\right) ^{\ast }\mathbf{A}^{-1}\right)
=\max \left\{ \left\vert \sigma _{k}\right\vert \text{, }1\leq k\leq
n\right\}
\end{equation*}%
is the spectral radius of $\left( \mathbf{A}^{-1}\right) ^{\ast }\mathbf{A}%
^{-1}$ with the eigenvalues $\sigma _{k}$, $1\leq k\leq n$. Let $\phi _{k}$, 
$k\in \mathbb{N}$ satisfies conditions \ref{DEF-EB}, \ref{C2} and \ref{C4}.
Then%
\begin{equation*}
\min \left\{ \mathrm{rad}\left( \mathbf{A}B_{\left( \mathrm{j},p\right)
}^{n}\cap L_{s}\left\vert B_{\left( \mathrm{j},q\right) }^{n}\cap
L_{s}\right. \right) \left\vert L_{s}\in \mathbb{G}\left( s,n\right) \right.
\right\} \geq C\varrho _{n}.
\end{equation*}%
for any $s$, $C_{1}n\leq s\leq C_{2}n$, $0<C_{1}<C_{2}<1$, $1\leq q\leq
p\leq \infty $.
\end{theorem}

\begin{proof}
Let $p=\infty $ and $q=1$. General case $1\leq q\leq p\leq \infty $ follows
by embedding. Observe that $B_{\left( \mathrm{J},\infty \right) }^{n}\subset
B_{\left( \mathrm{2}\right) }^{n}$. Therefore, $\mathbf{A}B_{\left( \mathrm{J%
},\infty \right) }^{n}\subset \mathbf{A}B_{\left( \mathrm{2}\right) }^{n}$.
Using (\ref{V1}) we get%
\begin{equation*}
\mathrm{Vol}_{n}\left( \mathbf{A}B_{\left( \mathrm{J},\infty \right)
}^{n}\right) =\int_{B_{\left( \mathrm{J},\infty \right) }^{n}}dz
\end{equation*}%
\begin{equation*}
=\int_{\mathrm{P}\left( L_{s}^{\perp }\right) B_{\left( \mathrm{J},\infty
\right) }^{n}}\mathrm{Vol}_{s}\left( \mathbf{A}B_{\left( \mathrm{J},\infty
\right) }^{n}\cap \left( z+L_{s}\right) \right) dz
\end{equation*}%
\begin{equation*}
\leq \mathrm{Vol}_{s}\left( \mathbf{A}B_{\left( \mathrm{J},\infty \right)
}^{n}\cap L_{s}\right) \mathrm{Vol}_{n-s}\left( \mathrm{P}\left(
L_{s}^{\perp }\right) \mathbf{A}B_{\left( \mathrm{J},\infty \right)
}^{n}\right)
\end{equation*}%
\begin{equation}
\leq \mathrm{Vol}_{s}\left( \mathbf{A}B_{\left( \mathrm{J},\infty \right)
}^{n}\cap L_{s}\right) \mathrm{Vol}_{n-s}\left( \mathrm{P}\left(
L_{s}^{\perp }\right) \mathbf{A}B_{\left( 2\right) }^{n}\right) .
\label{R12}
\end{equation}%
From Lemma 1 \cite{KU-3} follows that%
\begin{equation}
\mathrm{Vol}_{n-s}\left( \mathrm{P}\left( L_{s}^{\perp }\right) \mathbf{A}%
B_{\left( 2\right) }^{n}\right) \leq 3^{n}\varrho _{n}^{s-n}\left\vert \det 
\mathbf{A}\right\vert \mathrm{Vol}_{s}\left( \mathbf{A}B_{\left( 2\right)
}^{s}\right)  \label{R13}
\end{equation}%
for any $L_{s}^{\perp }\subset \mathbb{R}^{n}$. Since orthonormal system $%
\left\{ \phi _{k}\text{, }k\in \mathbb{N}\right\} $ is essentially bounded
then by Lemma 2 \cite{KU-3} we get%
\begin{equation}
\max \left\{ \Upsilon \left( L_{r},B_{\left( \mathrm{J},1\right)
}^{n}\right) \left\vert L_{r}\subset \mathbb{G}\left( r,n\right) \right.
\right\} \leq C^{n}\mathrm{Vol}_{r}\left( B_{\left( 2\right) }^{r}\right) ,
\label{R14}
\end{equation}%
where $r\geq \frac{2}{3}n$. Finally, comparing (\ref{R2}), (\ref{R11}), (\ref%
{R12}), (\ref{R13}) and (\ref{R14}) we get the proof.
\end{proof}

\bigskip

\section{Applications and Examples}

\label{EXAMPLES}

We start with some elements of Harmonic Analysis on manifolds which are
important for our applications. Consider a compact, homogeneous $d$%
-dimensional Riemannian manifold $\mathbb{M}^{d}$. Let $g$ its metric
tensor, $\upsilon $ its normalised volume element and $\Delta $ its
Laplace--Beltrami operator \cite{GINE}. In local coordinates $x_{l}$, $1\leq
l\leq d$,%
\begin{equation*}
\Delta =-\left( \overline{g}\right) ^{-\frac{1}{2}}\sum_{k}\frac{\partial }{%
\partial x_{k}}\left( \sum_{j}g^{jk}\left( \overline{g}\right) ^{\frac{1}{2}}%
\frac{\partial }{\partial x_{j}}\right) ,
\end{equation*}%
where%
\begin{equation*}
g_{jk}=g\left( \frac{\partial }{\partial x_{j}},\frac{\partial }{\partial
x_{k}}\right) \text{, \ }\overline{g}=\left\vert \det \left( g_{jk}\right)
\right\vert \text{, \ }\left( g^{jk}\right) =\left( g_{jk}\right) ^{-1}.
\end{equation*}%
If $\mathbb{M}^{d}$ is a two-point homogeneous space, i.e. is a sphere $%
\mathbb{S}^{d}$, $d=2,3,\cdots $, the complex projective space $\mathrm{P}%
^{d}\left( \mathbb{C}\right) $, $d=4,6,\cdots $, the quaternion projective
space $\mathrm{P}^{d}\left( \mathbb{H}\right) $, $d=8,12,\cdots $, or the
Cayley elliptic plane $\mathrm{P}^{16}\left( \mathrm{Cay}\right) $ then the
Laplace-Beltrami operator $\Delta $ is elliptic, self-adjoint and its
eigenvalues are%
\begin{equation*}
\theta _{k}=k\left( k+\alpha +\beta +1\right) \text{, }k\geq 0\text{,}
\end{equation*}%
where $\alpha =\beta =\frac{d-2}{2}$ if $\mathbb{M}^{d}=\mathbb{S}^{d}$; $%
\alpha =\frac{d-2}{2}$, $\beta =0$ if $\mathbb{M}^{d}=\mathrm{P}^{d}\left( 
\mathbb{C}\right) $; $\alpha =\frac{d-2}{2}$, $\beta =1$ if $\mathbb{M}^{d}=%
\mathrm{P}^{d}\left( \mathbb{H}\right) $; $\alpha =\frac{d-2}{2}$, $\beta =3$
if $\mathbb{M}^{d}=\mathrm{P}^{d}\left( \mathrm{Cay}\right) $. The
corresponding eigenspaces are $\mathrm{H}_{k}$, $k\geq 0$, $\dim \mathrm{H}%
_{k}=d_{k}$. In the case of the real projective spaces $\mathbb{M}^{d}=%
\mathrm{P}^{d}\left( \mathbb{R}\right) $, $d=2,3,\cdots $ we have%
\begin{equation*}
\theta _{2k}=2k\left( 2k+\alpha +\beta +1\right) ,k\geq 0,
\end{equation*}%
$\alpha =\beta =\frac{d-2}{2}$ and the corresponding eigenspaces are $%
\mathrm{H}_{2k}$, $k\geq 0$, $\dim \mathrm{H}_{2k}=d_{2k}$. The real Hilbert
space $L_{2}$ with the scalar product 
\begin{equation*}
\left[ f,g\right] =\int_{\mathbb{M}^{d}}fgd\upsilon
\end{equation*}%
has the decomposition $L_{2}=\oplus _{k=0}^{\infty }\mathrm{H}_{k}$ ($%
L_{2}=\oplus _{k=0}^{\infty }\mathrm{H}_{2k}$ if $\mathbb{M}^{d}=\mathrm{P}%
^{d}\left( \mathbb{R}\right) $, $d=2,3,\cdots $). Let $\mathcal{T}%
_{N}=\oplus _{k=0}^{N}\mathrm{H}_{k}\left( \mathbb{M}^{d}\right) $ if $%
\mathbb{M}^{d}=\mathbb{S}^{d}$, $\mathrm{P}^{d}\left( \mathbb{C}\right) $, $%
\mathrm{P}^{d}\left( \mathbb{H}\right) $, $\mathrm{P}^{16}\left( \mathrm{Cay}%
\right) $ and $\mathcal{T}_{2N}=\oplus _{k=0}^{N}\mathrm{H}_{2k}\left( 
\mathbb{M}^{d}\right) $ if $\mathbb{M}^{d}=\mathrm{P}^{d}\left( \mathbb{R}%
\right) $. Let $\left\{ Y_{j}^{k}\text{, }1\leq j\leq d_{k}\right\} $ be a
fixed orthonormal basis of $\mathrm{H}_{k}$, $Y_{j}^{k}\rightarrow \mathbb{R}
$. Then for any $\phi \in L_{1}$ we get a formal Fourier series 
\begin{equation*}
\phi \sim \sum_{k=0}^{\infty }\sum_{j=0}^{d_{k}}c_{k,j}\left( \phi \right)
Y_{j}^{k}\text{, }c_{k,j}=\left[ \phi ,Y_{j}^{k}\right] .
\end{equation*}%
In the case of $\mathbb{M}^{d}=\mathrm{P}^{d}\left( \mathbb{R}\right) $, $%
d=2,3,\cdots $ for each $\mathrm{H}_{2k}$ we have an orthonormal basis $%
\left\{ Y_{j}^{2k}\text{, }1\leq j\leq d_{2k}\right\} $ and for any $\phi
\in L_{1}$ we have a formal Fourier series 
\begin{equation*}
\phi \sim \sum_{k=0}^{\infty }\sum_{j=0}^{d_{2k}}c_{2k,j}\left( \phi \right)
Y_{j}^{2k}\text{, }c_{2k,j}=\left[ \phi ,Y_{j}^{2k}\right] .
\end{equation*}%
Consider in more details two-point homogeneous Riemannian manifolds (i..e. $%
\mathbb{S}^{d}$, $\mathrm{P}^{d}\left( \mathbb{R}\right) $, $\mathrm{P}%
^{d}\left( \mathbb{C}\right) $, $\mathrm{P}^{d}\left( \mathbb{H}\right) $, $%
\mathrm{P}^{16}\left( \mathrm{Cay}\right) $). Each such manifold can be
represented as the orbit space of a certain subgroup $\mathcal{H}$ of the
orthogonal group $\mathcal{G}$, that is, $\mathbb{M}^{d}=\mathcal{G}/%
\mathcal{H}$. All manifolds $\mathbb{M}^{d}$ considered here carry closed
geodesics of length $2L$, where $L\ $is the diameter of the space $\mathcal{G%
}/\mathcal{H}$, that is, the maximum distance between two arbitrary points.
Recall that a function on $\mathbb{M}^{d}=\mathcal{G}/\mathcal{H}$ is
invariant under the left action of the group $\mathcal{H}$ on the manifold $%
\mathbb{M}^{d}$ if and only if it depends only on the distance between its
argument and the pole $\mathbf{o}$. On any manifold $\mathbb{M}^{d}$ under
consideration are defined a Riemannian metric $d(\cdot ,\cdot )$, the
invariant Haar measure $\nu $ and an invariant differential operator of the
second order $\Delta $, the Laplace--Beltrami operator. A function $Z:%
\mathbb{M}^{d}\rightarrow \mathbb{R}$ is called $\mathcal{H}$-invariant or
zonal if $Z(h^{-1}\cdot )=Z(\cdot )$ for all $h\in \mathcal{H}$. The point $%
\mathbf{o}$ which is invariant under all motions of $\mathcal{H}$ is called
the pole of $\mathbb{M}^{d}$. Observe that the distance between any point $x$
on $\mathbb{M}^{d}$ and the pole $\mathbf{o}$ is at most $L$. Consequently, $%
\mathcal{H}$-invariant (zonal) functions $Z$ on $\mathbb{M}^{d}$ can be
identified with univariate functions $Z(\cos (2\lambda ($\textperiodcentered 
$))):[0,L]\rightarrow \mathbb{R}$. Moreover, for each zonal function $Z$ on $%
\mathbb{M}^{d}$ we have a univariate function $\widetilde{Z}($%
\textperiodcentered $)$, defined by $Z(x)=\widetilde{Z}(\cos (2\lambda d(x,%
\mathbf{o})))$, $x\in \mathbb{M}^{d}$ where $\lambda =\pi /(2L)$ for $%
\mathbb{S}^{d}$, $d=2,3,...$, $\mathbb{P}^{d}(\mathbb{C})$, $d=4,6,...$, $%
\mathbb{P}^{d}(\mathbb{H})$, $d=8,12,...$, or $\mathrm{P}^{16}(\mathrm{Cay})$%
. If $\mathbb{M}^{d}=\mathbb{P}^{d}(\mathbb{R})$, $d=2,3,...$, then $\lambda
=\pi /(4L)$. If $\lambda =\pi /(2L)$ then $\widetilde{Z}($%
\textperiodcentered $):[-1,1]\rightarrow \mathbb{R}$, and if $\lambda =\pi
/(4L)$, then $\widetilde{Z}($\textperiodcentered $):[0,1]\rightarrow \mathbb{%
R}$. See \cite{11}, \cite{12}, \cite{7}, \cite{35}, \cite{KU} for more
information. The elementary zonal functions are eigenfunctions of the
Laplace--Beltrami operator $\Delta $. We denote them by $Z_{k}$, $k\in 
\mathbb{N\cup }\left\{ 0\right\} $, $Z_{k}\equiv 1$. We will need dimensions
of $\mathcal{T}_{n}=\oplus _{k=0}^{N}\mathrm{H}_{k}\left( \mathbb{M}%
^{d}\right) $, $\mathbb{M}^{d}=\mathbb{S}^{d}$, $\mathbb{P}^{d}(\mathbb{C})$%
, $\mathbb{P}^{d}(\mathbb{H})$, $\mathrm{P}^{16}(\mathrm{Cay})$ ($\mathcal{T}%
_{2n}=\oplus _{k=0}^{N}\mathrm{H}_{2k}\left( \mathrm{P}^{d}\left( \mathbb{R}%
\right) \right) $).

\begin{theorem}
\label{TH-DIM} \cite{KU-1} For any $N\geq 0$ we have%
\begin{equation*}
\dim \oplus _{k=0}^{N}\mathrm{H}_{k}\left( \mathbb{S}^{d}\right) =\frac{%
\left( 2N+d\right) \left( N+d-1\right) !}{d!N!}\text{, }d=2,3,\cdots ,
\end{equation*}%
\begin{equation*}
\dim \oplus _{k=0}^{N}\mathrm{H}_{2k}\left( \mathrm{P}^{d}\left( \mathbb{R}%
\right) \right) =\frac{\left( 2N+d\right) !}{d!\left( 2N\right) !}\text{, }%
d=2,3,\cdots ,
\end{equation*}%
\begin{equation*}
\dim \oplus _{k=0}^{N}\mathrm{H}_{k}\left( \mathrm{P}^{d}\left( \mathbb{C}%
\right) \right) =\frac{\left( \left( N+\frac{d}{2}\right) !\right) ^{2}}{%
\left( \left( \frac{d}{2}\right) !\right) ^{2}\left( \left( N\right)
!\right) ^{2}}\text{, }d=4,6,8,\cdots ,
\end{equation*}%
\begin{equation*}
\dim \oplus _{k=0}^{N}\mathrm{H}_{k}\left( \mathrm{P}^{d}\left( \mathbb{H}%
\right) \right) =\frac{\left( N+\frac{d}{2}+1\right) !\left( N+\frac{d}{2}%
\right) !}{\left( \frac{d}{2}+1\right) !\left( \frac{d}{2}\right) !N!\left(
N+1\right) !}\text{, }d=8,12,\cdots ,
\end{equation*}%
\begin{equation*}
\dim \oplus _{k=0}^{N}\mathrm{H}_{k}\left( \mathrm{P}^{16}\left( \mathrm{Cay}%
\right) \right) =\frac{\left( N+8\right) !\left( N+11\right) !}{%
268240896000N!\left( N+3\right) !}.
\end{equation*}
\end{theorem}

Observe that by Theorem \ref{TH-DIM} we have%
\begin{equation}
n=\dim \mathcal{T}_{N}\asymp N^{d}  \label{DIM-DIM}
\end{equation}%
for any manifolds under consideration.

Fix an orthonormal basis $\left\{ Y_{j}^{k},1\leq k\leq d_{k}\right\} $ of $%
\mathrm{H}_{k}$, where $Y_{j}^{k}:\mathbb{M}^{d}\rightarrow \mathbb{R}$. The
addition formula \cite{GINE} (see also \cite{KU-UMJ}, \cite{KU-T}) states
that for any $x\in \mathbb{M}^{d}=\mathbb{S}^{d}$, $\mathrm{P}^{d}\left( 
\mathbb{C}\right) $, $\mathrm{P}^{d}\left( \mathbb{H}\right) $, $\mathrm{P}%
^{16}\left( \mathrm{Cay}\right) $,%
\begin{equation}
\sum_{j=1}^{d_{k}}\left( Y_{j}^{k}\left( x\right) \right) ^{2}=d_{k},
\label{ADD}
\end{equation}%
or%
\begin{equation}
\dim \mathcal{T}_{N}=\sum_{k=0}^{N}\sum_{j=1}^{d_{k}}\left( Y_{j}^{k}\left(
x\right) \right) ^{2}=\sum_{k=0}^{N}d_{k}=\dim \oplus _{k=0}^{N}\mathrm{H}%
_{k}\left( \mathbb{M}^{d}\right) .  \label{ADD-1}
\end{equation}%
In the case $\mathbb{M}^{d}=\mathrm{P}^{d}\left( \mathbb{R}\right) $ we get 
\begin{equation*}
\dim \mathcal{T}_{2N}=\sum_{k=0}^{N}\sum_{j=1}^{d_{2k}}\left(
Y_{j}^{2k}\left( x\right) \right) ^{2}=\dim \oplus _{k=0}^{N}\mathrm{H}%
_{2k}\left( \mathbb{M}^{d}\right) .
\end{equation*}%
Standard sets of smooth functions can be introduced by using multiplier
operators. Consider the case $\mathbb{M}^{d}=\mathbb{S}^{d}$, $\mathrm{P}%
^{d}\left( \mathbb{C}\right) $, $\mathrm{P}^{d}\left( \mathbb{H}\right) $, $%
\mathrm{P}^{16}\left( \mathrm{Cay}\right) $. Let $\varphi \in L_{p}$, $1\leq
p\leq \infty $,%
\begin{equation*}
\varphi \sim \sum_{k=0}^{\infty }\sum_{j=1}^{d_{k}}c_{k,j}\left( \varphi
\right) Y_{j}^{k}
\end{equation*}%
and $\Lambda =\left\{ \lambda \left( k\right) \text{, }k\in \left\{
0\right\} \cup \mathbb{N}\right\} $ be a sequence of real numbers. If for
each $\varphi \in L_{p}$ there is a function $f=\Lambda \varphi \in L_{q}$
such that 
\begin{equation*}
f\sim \sum_{k=0}^{\infty }\lambda \left( k\right)
\sum_{j=1}^{d_{k}}c_{k,j}\left( \varphi \right) Y_{j}^{k}
\end{equation*}%
then we say that the multiplier $\Lambda $ is of type $\left( p,q\right) $.
We say that $f\in \mathbb{R\oplus }\Lambda U_{p}$ if $\varphi \in U_{p}$. In
particular, standard Sobolev classes $W_{p}^{\gamma }\left( \mathbb{M}%
^{d}\right) $ on $\mathbb{M}^{d}$ are defined as sets of functions $f$ \
representable in the form 
\begin{equation*}
f\sim c+\sum_{k=1}^{\infty }\left( \theta _{k}\right) ^{-\frac{\gamma }{2}%
}\sum_{j=1}^{d_{k}}c_{k,j}\left( \varphi \right) Y_{j}^{k}
\end{equation*}%
\begin{equation*}
=c+\sum_{k=1}^{\infty }\left( k\left( k+\alpha +\beta +1\right) \right) ^{-%
\frac{\gamma }{2}}\sum_{j=1}^{d_{k}}c_{k,j}\left( \varphi \right) Y_{j}^{k},
\end{equation*}%
where $\left\Vert \varphi \right\Vert _{p}\leq 1$ and $c\in \mathbb{R}$.
Similarly, in the case $\mathbb{M}^{d}=\mathrm{P}^{d}\left( \mathbb{R}%
\right) $ we have%
\begin{equation*}
\varphi \sim \sum_{k=0}^{\infty }\sum_{j=1}^{d_{2k}}c_{2k,j}\left( \varphi
\right) Y_{j}^{2k}\text{, }
\end{equation*}%
We say that $f\in \mathbb{R\oplus }\Lambda U_{p}$ if 
\begin{equation*}
f\sim c+\sum_{k=0}^{\infty }\lambda \left( k\right)
\sum_{j=1}^{d_{2k}}c_{2k,j}\left( \varphi \right) Y_{j}^{2k},
\end{equation*}%
where $\varphi \in U_{p}$. In particular, standard Sobolev classes $%
W_{p}^{\gamma }\left( \mathrm{P}^{d}\left( \mathbb{R}\right) \right) $ on $%
\mathrm{P}^{d}\left( \mathbb{R}\right) $ are defined as sets of functions $f$
\ representable in the form 
\begin{equation*}
f\sim c+\sum_{k=1}^{\infty }\left( \theta _{2k}\right) ^{-\frac{\gamma }{2}%
}\sum_{j=1}^{d_{2k}}c_{2k,j}\left( \varphi \right) Y_{j}^{2k}
\end{equation*}%
\begin{equation*}
=c+\sum_{k=1}^{\infty }\left( 2k\left( 2k+d-3\right) \right) ^{-\frac{\gamma 
}{2}}\sum_{j=1}^{d_{k}}c_{k,j}\left( \varphi \right) Y_{j}^{k}\text{, }%
\left\Vert \varphi \right\Vert _{p}\leq 1.
\end{equation*}%
It was shown in \cite{MARZO} (see also \cite{KU-1}) that the system 
\begin{equation*}
\left\{ Y_{j}^{k}\text{, }1\leq j\leq d_{k}\text{, }k\in \left\{ 0\right\}
\cup \mathbb{N}\right\}
\end{equation*}%
($\left\{ Y_{j}^{2k}\text{, }1\leq j\leq d_{2k}\text{, }k\in \left\{
0\right\} \cup \mathbb{N}\right\} $ in the case $\mathrm{P}^{d}\left( 
\mathbb{R}\right) $) is essentially bounded, i.e. satisfies Condition \ref%
{DEF-EB}. It is known \cite{FENG} that the system $\left\{ Y_{j}^{k}\text{, }%
1\leq j\leq d_{k}\text{, }k\in \left\{ 0\right\} \cup \mathbb{N}\right\} $ ($%
\left\{ Y_{j}^{2k}\text{, }1\leq j\leq d_{2k}\text{, }k\in \left\{ 0\right\}
\cup \mathbb{N}\right\} $ in the case $\mathrm{P}^{d}\left( \mathbb{R}%
\right) $) satisfies Condition \ref{C1} and Condition \ref{C2}. From the
definition of $Y_{j}^{k}$, $1\leq j\leq d_{k}$, $k\in \left\{ 0\right\} \cup 
\mathbb{N}$ ($\left\{ Y_{j}^{2k}\text{, }1\leq j\leq d_{2k}\text{, }k\in
\left\{ 0\right\} \cup \mathbb{N}\right\} $ in the case $\mathrm{P}%
^{d}\left( \mathbb{R}\right) $) follows Condition \ref{C3}. Condition \ref%
{C4} follows from (\ref{ADD}).

We prove upper and lower bounds just in the case $\mathbb{M}^{d}=\mathbb{S}%
^{d}$, $\mathrm{P}^{d}\left( \mathbb{C}\right) $, $\mathrm{P}^{d}\left( 
\mathbb{H}\right) $, $\mathrm{P}^{16}\left( \mathrm{Cay}\right) $. The proof
in the case $\mathbb{M}^{d}=\mathrm{P}^{d}\left( \mathbb{R}\right) $ is
similar. Let 
\begin{equation*}
\Delta ^{0}\lambda (k)=\lambda (k)\text{, }\Delta ^{1}\lambda (k)=\lambda
(k)-\lambda (k+1)\text{, }
\end{equation*}%
\begin{equation*}
\Delta ^{s+1}\lambda (k)=\Delta ^{s}\lambda (k)-\Delta ^{s}\lambda (k+1),
\end{equation*}%
\begin{equation*}
C_{k}^{\left( \delta \right) }=\frac{\Gamma (k+\delta +1)}{\Gamma (\delta
+1)\Gamma (k+1)}\asymp k^{\delta }\text{, }k\rightarrow \infty ,
\end{equation*}%
\begin{equation*}
S_{k}^{(\delta )}=\frac{1}{C_{k}^{(\delta )}}\sum_{m=0}^{k}C_{k-m-}^{(\delta
)}Z_{m}.
\end{equation*}%
Let $Z$ be a zonal integrable function on $\mathbb{M}^{d}$. For any
integrable function $g$ we can define convolution $h$ on $\mathbb{M}^{d}$ as
the following%
\begin{equation*}
h\left( \cdot \right) =\left( Z\ast g\right) \left( \cdot \right) =\int_{%
\mathbb{M}^{d}}\widetilde{Z}\left( \cos \left( 2\lambda d\left( \cdot
,x\right) \right) \right) g\left( x\right) d\nu \left( x\right) .
\end{equation*}%
For convolutions on $\mathbb{M}^{d}$ we have Young inequality%
\begin{equation*}
\left\Vert Z\ast g\right\Vert _{q}\leq \left\Vert Z\right\Vert
_{p}\left\Vert g\right\Vert _{r}\text{, }\frac{1}{q}=\frac{1}{p}+\frac{1}{r}%
-1\text{, }1\leq p,q,r\leq \infty .
\end{equation*}%
Note that if $Z\in L_{1}$ and%
\begin{equation*}
Z\sim \sum_{k=0}^{\infty }\lambda \left( k\right) Z_{k}\text{, }Z_{k}\in 
\mathrm{H}_{k},
\end{equation*}%
then%
\begin{equation*}
Z\ast h\sim \sum_{k=0}^{\infty }\lambda \left( k\right)
\sum_{j=0}^{d_{k}}c_{k,j}\left( h\right) Y_{j}^{k}
\end{equation*}%
for each $h\in L_{1}$, that is , the convolution of a function $h$ acts as
the multiplier operator $\Lambda $.

To get the upper bounds we need the following statement.

\begin{theorem}
\label{TH-UP} \cite{KU-1} \cite{BKLT} Let $\mathbb{M}^{d}=\mathbb{S}^{d},%
\mathrm{P}^{d}\left( \mathbb{C}\right) ,\mathrm{P}^{d}\left( \mathbb{H}%
\right) ,\mathrm{P}^{16}\left( \mathrm{Cay}\right) $, $\Lambda =\left\{
\lambda \left( k\right) \text{, }k\in \left\{ 0\right\} \cup \mathbb{N}%
\right\} $ be a multiplier operator, $\Lambda :L_{p}\rightarrow L_{q}$, $%
1\leq q\leq p\leq \infty $, and 
\begin{equation*}
l=\left\{ 
\begin{array}{cc}
\frac{d+1}{2}, & d=3,5,\cdots , \\ 
\frac{d+2}{2}, & d=2,4,\cdots ,%
\end{array}%
\right.
\end{equation*}%
where $d$ is the dimension of $\ \mathbb{M}^{d}$. Suppose that 
\begin{equation*}
\lim_{k\rightarrow \infty }\left\vert \Delta ^{s}\lambda \left( k\right)
\right\vert k^{s}=0\text{, }0\leq s\leq l
\end{equation*}%
and 
\begin{equation*}
\sum_{k=1}^{\infty }\left\vert \Delta ^{l+1}\lambda \left( k\right)
\right\vert k^{l}<\infty .
\end{equation*}%
Then%
\begin{equation*}
\left\Vert \Lambda \left\vert L_{p}\rightarrow L_{p}\right. \right\Vert \leq
\left\vert \lambda \left( 0\right) \right\vert +C\sum_{k=1}^{\infty
}\left\vert \Delta ^{l+1}\lambda \left( k\right) \right\vert k^{l}
\end{equation*}%
and%
\begin{equation*}
E\left( \Lambda U_{p}\text{, }\mathcal{T}_{n}\text{, }L_{q}\right) \ll
\sup_{f\in \Lambda U_{p}}\left\Vert f-t_{N}\left( f\right) \right\Vert _{q}
\end{equation*}%
\begin{equation*}
\ll \sum_{k=N+1}^{\infty }\left\vert \Delta ^{l+1}\lambda \left( k\right)
\right\vert k^{l}\text{, }1\leq q\leq p\leq \infty ,
\end{equation*}%
where 
\begin{equation*}
t_{N}\left( f\right) =\lambda \left( 0\right) c_{0,1}\left( \varphi \right)
+\left( \sum_{k=1}^{N}\Delta ^{l+1}\lambda \left( k\right)
C_{k}^{l}S_{k}^{l}\right) \ast \varphi ,
\end{equation*}%
where $f=\Lambda \varphi $, $\left\Vert \varphi \right\Vert _{p}\leq 1.$
\end{theorem}

Note that the system of orthonormal harmonics $\left\{ Y_{j}^{k}\text{, }%
1\leq j\leq d_{k}\text{, }k\in \left\{ 0\right\} \cup \mathbb{N}\right\} $
if $\mathbb{M}^{d}=\mathbb{S}^{d}$, $\mathrm{P}^{d}\left( \mathbb{C}\right) $%
, $\mathrm{P}^{d}\left( \mathbb{H}\right) $, $\mathrm{P}^{16}\left( \mathrm{%
Cay}\right) $ and $\left\{ Y_{j}^{2k}\text{, }1\leq j\leq d_{k}\text{, }k\in
\left\{ 0\right\} \cup \mathbb{N}\right\} $ if $\mathbb{M}^{d}=\mathrm{P}%
^{d}\left( \mathbb{R}\right) $ satisfies Condition \ref{C1} and Condition %
\ref{C2} \cite{FENG}. Condition \ref{C3} follows from the definition and
Condition \ref{C4} follows from (\ref{ADD}) and (\ref{ADD-1}). Also, the
system of orthonormal harmonics satisfies Condition \ref{DEF-EB} \cite{MARZO}%
, \cite{KU-1}.

Applying Theorem \ref{MAIN-U} and Theorem \ref{TH-UP} we get

\begin{corollary}
\label{COR1} Let 
\begin{equation*}
l=\left\{ 
\begin{array}{cc}
\frac{d+1}{2}, & d=3,5,\cdots , \\ 
\frac{d+2}{2}, & d=2,4,\cdots ,%
\end{array}%
\right.
\end{equation*}%
where $d$ is the dimension of $\ \mathbb{M}^{d}$. Suppose that 
\begin{equation*}
\lim_{k\rightarrow \infty }\left\vert \Delta ^{s}\lambda \left( k\right)
\right\vert k^{s}=0\text{, }0\leq s\leq l
\end{equation*}%
and 
\begin{equation*}
\sum_{k=1}^{\infty }\left\vert \Delta ^{l+1}\lambda \left( k\right)
\right\vert k^{l}<\infty .
\end{equation*}%
Then 
\begin{equation*}
\kappa _{n}\left( \Lambda U_{\infty }\right) \ll \sum_{k=N+1}^{\infty
}\left\vert \Delta ^{l+1}\lambda \left( k\right) \right\vert k^{l}.
\end{equation*}
\end{corollary}

Observe that the sequence $\lambda \left( k\right) =\left( k\left( k+\alpha
+\beta +1\right) \right) ^{-\frac{\gamma }{2}}$, $\gamma >0$ satisfies the
conditions of Corollary \ref{COR1}. Hence using (\ref{DIM-DIM}) we obtain

\label{COR1-SOB} For any $\gamma >0$ we have%
\begin{equation*}
\kappa _{n}^{^{\prime }}\left( W_{\infty }^{\gamma }\right) =\kappa
_{n}\left( W_{\infty }^{\gamma }\right) \ll N^{-\gamma }\asymp n^{-\frac{%
\gamma }{d}}.
\end{equation*}%
Let us turn to the lower bounds. Let 
\begin{equation*}
l_{N}=\left\vert \eta \left( 0\right) \right\vert +\sum_{k=1}^{2N}\left\vert
\Delta ^{l+1}\eta \left( k\right) \right\vert k^{l},
\end{equation*}%
\begin{equation*}
\eta \left( k\right) =\left\{ 
\begin{array}{cc}
\lambda ^{-1}\left( k\right) \mu \left( \frac{k}{2N}\right) , & 0\leq k\leq
2N, \\ 
0, & k\geq 2N+1,%
\end{array}%
\right.
\end{equation*}%
\begin{equation*}
\mu \left( x\right) =1+\int_{0}^{x}\nu \left( t\right) dt\text{, }x\geq 0,
\end{equation*}%
\begin{equation*}
\nu \left( t\right) =\left\{ 
\begin{array}{cc}
0, & 0\leq t\leq \frac{1}{2}, \\ 
\xi \left( t\right) , & \frac{1}{2}<t<1, \\ 
0, & t\geq 1%
\end{array}%
\right.
\end{equation*}%
and%
\begin{equation*}
\xi \left( t\right) =-\omega ^{-1}\exp \left( \frac{1}{\left( t-\frac{1}{2}%
\right) \left( t-1\right) }\right) ,
\end{equation*}%
\begin{equation*}
\omega =\int_{\frac{1}{2}}^{1}\exp \left( \frac{1}{\left( t-\frac{1}{2}%
\right) \left( t-1\right) }\right) dt.
\end{equation*}

\begin{corollary}
\label{COR2} Let $\mathbb{M}^{d}=\mathbb{S}^{d}$, $\mathrm{P}^{d}\left( 
\mathbb{R}\right) $, $\mathrm{P}^{d}\left( \mathbb{C}\right) $, $\mathrm{P}%
^{d}\left( \mathbb{H}\right) $, $\mathrm{P}^{16}\left( \mathrm{Cay}\right) $
and $\Lambda =\left\{ \lambda \left( k\right) \neq 0\text{, }k\in \left\{
0\right\} \cup \mathbb{N}\right\} $ be a multiplier operator. Then for some $%
C_{1}>0$ and any $n\in \mathbb{N}$ we have 
\begin{equation*}
\kappa _{n}^{^{\prime }}\left( \Lambda U_{\infty }\right) \geq
C_{1}l_{2N}^{-1}.
\end{equation*}%
In particular, 
\begin{equation*}
\kappa _{n}^{^{\prime }}\left( W_{\infty }^{\gamma }\right) \gg n^{-\frac{%
\gamma }{d}}.
\end{equation*}
\end{corollary}

\begin{proof}
Consider just the case $\mathbb{M}^{d}=\mathbb{S}^{d}$, $\mathrm{P}%
^{d}\left( \mathbb{C}\right) $, $\mathrm{P}^{d}\left( \mathbb{H}\right) $, $%
\mathrm{P}^{16}\left( \mathrm{Cay}\right) $. The case $\mathrm{P}^{d}\left( 
\mathbb{R}\right) $ is similar. Since for any $\mathbb{M}^{d}$ under
consideration the system of orthonormal harmonics $\left\{ Y_{j}^{k}\text{, }%
1\leq j\leq d_{k}\text{, }k\in \left\{ 0\right\} \cup \mathbb{N}\right\} $
satisfies Condition \ref{C2}, Condition \ref{C3} and Condition\ \ref{C4}
then applying Theorem \ref{LOWER-G} we get $\kappa _{n}^{^{\prime }}\left(
\Lambda U_{\infty }\right) \geq C_{1}\rho _{m}$, where $\rho _{m}$ is such
that $\rho _{m}U_{\infty }\cap \mathcal{T}_{m}\subset \Lambda U_{\infty }$.
It was shown in \cite{KU-1} p.25 that under conditions of Corollary \ref%
{COR2} we have 
\begin{equation*}
Cl_{2N}^{-1}U_{\infty }\cap \oplus _{m=0}^{2N}\mathrm{H}_{m}\subset \Lambda
U_{\infty },
\end{equation*}%
In particular, if $\lambda \left( k\right) =\left( k\left( k+\alpha +\beta
+1\right) \right) ^{-\frac{\gamma }{2}}$, $\gamma >0$ then applying (\ref%
{DIM-DIM}) and \cite{KU-1} p. 26 we get 
\begin{equation*}
l_{2N}^{-1}\ll N^{-\gamma }\asymp n^{-\frac{\gamma }{d}}.
\end{equation*}
\end{proof}

\begin{corollary}
\label{COR3} Let $\Lambda =\left\{ \lambda \left( k\right) \text{, }k\in
\left\{ 0\right\} \cup \mathbb{N}\right\} $ be a decreasing sequence of real
positive numbers. Let%
\begin{equation*}
\lim_{k\rightarrow \infty }\left\vert \Delta ^{s}\lambda \left( k\right)
\right\vert k^{s}=0\text{, }0\leq s\leq l
\end{equation*}%
and 
\begin{equation*}
\sum_{k=1}^{\infty }\left\vert \Delta ^{l+1}\lambda \left( k\right)
\right\vert k^{l}<\infty .
\end{equation*}%
Then for any two-point homogeneous space $\mathbb{M}^{d}=\mathbb{S}^{d}$, $%
\mathrm{P}^{d}\left( \mathbb{R}\right) $, $\mathrm{P}^{d}\left( \mathbb{C}%
\right) $, $\mathrm{P}^{d}\left( \mathbb{H}\right) $, $\mathrm{P}^{16}\left( 
\mathrm{Cay}\right) $ we have%
\begin{equation*}
C_{1}\lambda \left( n\right) \leq d^{s}\left( \Lambda U_{p},L_{q}\right)
\leq C_{2}\sum_{k=N+1}^{\infty }\left\vert \Delta ^{l+1}\lambda \left(
k\right) \right\vert k^{l},
\end{equation*}%
\begin{equation*}
C_{3}\lambda \left( n\right) \leq d_{s}\left( \Lambda U_{p},L_{q}\right)
\leq C_{4}\sum_{k=N+1}^{\infty }\left\vert \Delta ^{l+1}\lambda \left(
k\right) \right\vert k^{l},
\end{equation*}%
where $1\leq q\leq p\leq \infty $, $s\geq C_{5}n$ and%
\begin{equation*}
l=\left\{ 
\begin{array}{cc}
\frac{d+1}{2}, & d=3,5,\cdots , \\ 
\frac{d+2}{2}, & d=2,4,\cdots .%
\end{array}%
\right.
\end{equation*}%
In particular, if $\lambda \left( k\right) =\left( k\left( k+\alpha +\beta
+1\right) \right) ^{-\frac{\gamma }{2}}$ then%
\begin{equation*}
d^{s}\left( W_{p}^{\gamma },L_{q}\right) \asymp d_{s}\left( W_{p}^{\gamma
},L_{q}\right) \asymp s^{-\frac{\gamma }{d}}\text{, }1\leq q\leq p\leq
\infty \text{, }\gamma >0.
\end{equation*}
\end{corollary}

\begin{proof}
\bigskip Consider the case $\mathbb{M}^{d}=\mathbb{S}^{d}$, $\mathrm{P}%
^{d}\left( \mathbb{C}\right) $, $\mathrm{P}^{d}\left( \mathbb{H}\right) $, $%
\mathrm{P}^{16}\left( \mathrm{Cay}\right) $. The case $\mathrm{P}^{d}\left( 
\mathbb{R}\right) $ is similar. Fix the system of orthonormal harmonics $%
\left\{ Y_{j}^{k}\text{, }1\leq j\leq d_{k}\text{, }k\in \left\{ 0\right\}
\cup \mathbb{N}\right\} $. Since one satisfies Condition \ref{DEF-EB},
Condition \ref{C2} and Condition\ \ref{C4} then by the definition of Gelfand
widths and Theorem \ref{RAD-MAIN} we get%
\begin{equation*}
d^{s}\left( \Lambda U_{\infty },L_{1}\right) \geq d^{s}\left( \Lambda
U_{\infty }\cap \mathcal{T}_{n},L_{1}\right)
\end{equation*}%
\begin{equation*}
\geq d^{s}\left( \mathrm{J}\mathbf{A}\mathrm{J}^{-1}U_{\infty }\cap \mathcal{%
T}_{n},L_{1}\cap \mathcal{T}_{n}\right) ,
\end{equation*}%
\begin{equation*}
\geq \min \left\{ \mathrm{rad}\left( \mathbf{A}B_{\left( \mathrm{j},p\right)
}^{n}\cap L_{s}\left\vert B_{\left( \mathrm{j},q\right) }^{n}\cap
L_{s}\right. \right) \left\vert L_{s}\in \mathbb{G}\left( s,n\right) \right.
\right\} \geq C\varrho _{n},
\end{equation*}%
where $\mathbf{A}=\mathrm{diag}\left( \lambda _{1},\cdots ,\lambda
_{n}\right) $, $\lambda _{1}\geq \lambda _{2}\geq \cdots \geq \lambda _{n}>0$%
, $1\leq k\leq n$, $\lambda _{k}=\lambda \left( k\right) $. It is easy to
check that $\left( \mathbf{A}^{-1}\right) ^{\ast }=\mathbf{A}^{-1}=\mathrm{%
diag}\left( \lambda _{1}^{-1},\cdots ,\lambda _{n}^{-1}\right) $,%
\begin{equation*}
\rho \left( \left( \mathbf{A}^{-1}\right) ^{\ast }\mathbf{A}^{-1}\right)
=\max \left\{ \left\vert \sigma _{k}\right\vert \text{, }1\leq k\leq
n\right\} =\lambda _{n}^{-2}.
\end{equation*}%
Therefore, 
\begin{equation*}
\varrho _{n}=\left( \rho \left( \left( \mathbf{A}^{-1}\right) ^{\ast }%
\mathbf{A}^{-1}\right) \right) ^{-\frac{1}{2}}=\lambda _{n}=\lambda \left(
n\right) .
\end{equation*}%
Lower bounds for Kolmogorov widths $d_{s}\left( \Lambda U_{p},L_{q}\right) $
follow by duality. Upper bounds follow from \ref{TH-UP}. If $\lambda \left(
k\right) =\left( k\left( k+\alpha +\beta +1\right) \right) ^{-\frac{\gamma }{%
2}}$ tnen \cite{KU-1} 
\begin{equation*}
E\left( W_{p}^{\gamma }\text{, }\mathcal{T}_{n}\text{, }L_{q}\right) \ll n^{-%
\frac{\gamma }{d}}\text{, }1\leq q\leq p\leq \infty \text{, }\gamma >0\text{.%
}
\end{equation*}
\end{proof}


\bigskip

\bigskip

\bigskip

\bigskip

\bigskip

\bigskip

\bigskip

\bigskip

\bigskip

\bigskip

\begin{thebibliography}{99}
\bibitem{BAKHVALOV} N.S. Bakhvalov, On optimal linear methods of
approximation of operators on convex classes of functions, Zh. Vychisl. Mat.
Mat. Fiz. 11 (1971), \ 1014-1018.

\bibitem{BKLT} B. Bordin, A.K. Kushpel, J. Levesley and S.A. Tozoni,
Estimates of $n$-widths of Sobolev's classes on compact globally symmetric
spaces of rank one, J. Funct. Anal. 202 (2003), 307--326.

\bibitem{BM} J.K. Bourgain, V.D. Milman, New volume ratio properties for
convex bodies in $\mathbb{R}^{n}$, Invent. Math. 88 (1987) 319--340.

\bibitem{FENG} G. Brown, F. Dai, Approximation of smooth functions on
compact two-point homogeneous spaces, J. Func. Anal. 220 (2005) 401-423.


\bibitem{5} E. Cartan, Sur la d\'{e}termination d'un systeme orthogonal
complet dans un espace de Riemann sym\'{e}trique clos, Rend. Circ. Mat.
Palermo 53 (1929), 217--252.


\bibitem{DEPC} U. Depczinski, J. St\"{o}kler, A differential geometric
approach to equidistributed knots on Riemannian manifolds, In: Approximation
Theory IX, Vol. 1 (C.K. Chui, L.L. Schumaker eds.), Vanderbilt Univ. Press,
1998, 97-104.




\bibitem{7} R. Gangolli, Positive definite kernels on homogeneous spaces and
certain stochastics processes related to L\'{e}vy's Brownian motion of
several parameters, Ann. Inst. H. Poincar\'{e} Sect. B (N.S.) 3:2 (1967),
121--226.

\bibitem{GINE} E. Gin\'{e}, The addition formula for the eigenfunctions of
the Laplacian, Adv. Math. 18:1 (1975), 102--107.

\bibitem{GLASSER} L. Glasser, A.G. Every, Energies and spacings of point
charges on a sphere, J. Phys. A: Math. Gen. 25, (1992), 2473-2482.

\bibitem{GRABNER} P. Grabner, R.F. Tichy, Spherical designs, discrepancy and
numerical integration, Math. of Comp., 60, 201 (1993), 3227-336.


\bibitem{11} S. Helgason, Differential geometry and symmetric spaces, Pure
Appl. Math., vol. 12, Academic Press, New York--London 1962.

\bibitem{12} S. Helgason, The Radon transform on Euclidean spaces, compact
two-point homogeneous spaces and Grassmann manifolds, Acta Math. 113 (1965),
153--180.




\bibitem{KU-0} A.K. Kushpel, Optimal distribution of data points on $\mathbb{%
S}^{2}$ and approximation of Sobolev's classes in $L_{\infty }\left( \mathbb{%
S}^{2}\right) $, J. Concr. Appl. Math. 2(1) (2004) 77-90.

\bibitem{KU-2} A.K. Kushpel, S.A. Tozoni, On the problem of optimal
reconstruction, J. Fourier Anal. Appl. , 13(4) (2007) 459-475.

\bibitem{KU-FUNC} A.K. Kushpel, Optimal cubature formulas on compact
homogeneous manifolds, J. Funct. Anal. 257 (2009) 1621-1629.

\bibitem{KU-UMJ} A.K. Kushpel, On the Lebesgue constants, Ukrainian Math. J.
71(8) (2020) 1224--1233.

\bibitem{KU-T} A. Kushpel, The Lebesgue constants on projective spaces,
Turkish J. Math. 45(2) (2021), 856--863.

\bibitem{KUT} A.K. Kushpel, K. Ta\c{s}, The radii of sections of
origin-symmetric convex bodies and their applications, J. Complexity (2021)
101504.

\bibitem{KU} A. Kushpel, Lower bounds of cowidths and widths of multiplier
operators, J. Complexity (2022) 101614.

\bibitem{KU-3} A. Kushpel, Optimal recovery and volume estimates, J.
Complexity 79 (2023), 101780.

\bibitem{KU-1} A. Kushpel, John--L\"{o}wner ellipsoids and entropy of
multiplier operators on rank $1$ compact homogeneous manifolds, Sbornik
Mathematics, 216(2) (2025) 210-238. 

\bibitem{TEML} I.V. Limonova, Yu.V. Malykhin, and V.N. Temlyakov, One-sided
discretization inequalities and sampling recovery, Russian Math. Surveys
79(3) (2024) 515-545.


\bibitem{MARZO} J. Marzo, J. Ortega-Cerd\`{a}, Uniformly bounded polynomials
on the sphere, Bull. Lond. Math. Soc. 47 (2015) 883--891.







\bibitem{SAFF} E.B. Saff, A.B.J. Kuijlaars, Distribution of many points on a
sphere, The Math. Intelligencer 19, 1 (1997), 5-11.

\bibitem{SLOAN} E.M. Sloan, R.S. Wormsley, Constractive Approximation on the
Sphere, J. Approx. Theory, 103 (2000), 91-118.





\bibitem{35} H. Wang, Two-point homogeneous spaces, Ann. of Math. (2) 55
(1952), 177--191.



\end{thebibliography}
\end{document}